# Engaging with fallible and negotiable feedback: Undergraduates revise their proofs after dialogue with an LLM

Igor’ Kontorovich[1], Miriam N. Wallach[2], and Aliza Malek[2]

[1] Faculty of Education, The University of Hong Kong, Hong Kong SAR, China
[2] Technion – Israel Institute of Technology, Haifa, Israel
Corresponding author: Igor’ Kontorovich, igork@hku.hk, ORCID 0000-0002-3353-5445
Miriam N. Wallach, ORCID 0000-0002-7656-8853

**Abstract**

Large language models (LLMs) provide fallible, negotiable feedback because their comments can be invalid and can change when challenged. We examine what undergraduates do with such feedback on their own proofs and how the quality of the proofs changes. We asked first-year linear algebra students to write a proof without AI, discuss LLM-generated feedback on it with an LLM, and revise alone. The analysis assessed 30 proof pairs for validity, readability, and fluency. The findings showed that proofs that began with a validity gap improved (mean 4.88 to 6.38 of 9), and the others did not change. Three findings qualify the improvement. Students rejected unsound comments mainly where a comment misread their handwritten text, and they acted on some mathematically invalid comments. The LLMs withdrew 14 of 23 comments that students contested; none were fully valid. When LLMs held their position, students followed it in eight of nine cases. All validity repairs followed an LLM critique, and students initiated none on their own. We discuss what feedback on proofs demands of students when its provider is fallible and negotiable.

## 1 Introduction

Learning to write proofs depends on feedback, and providing feedback on proofs is costly. A lecturer must read each argument, identify where it breaks down, and write actionable comments (Moore, 2016). Even then, students often interpret comments differently from what the lecturer intended (Byrne et al., 2018). Large language models (LLMs) may help address both obstacles. An LLM can respond to a proof immediately, and students can clarify comments through an exchange with the LLM. Students already use LLMs in this way. In an Irish survey, 91% reported using generative artificial intelligence (genAI) for mathematical purposes (Ní Fhloinn & Feeney, 2026). In a first-year linear algebra course, Kontorovich and Wallach (under review) found that students often asked LLMs to judge the validity of their own ideas and solutions.

LLM-generated feedback differs from a lecturer’s in two respects. First, it is “fallible.” Its validity has been found to be inconsistent (Frieder et al., 2023), so an LLM’s comments on a student’s proof may be invalid. Second, its comments are “negotiable.” LLMs tend to defer to users who push back (Sharma et al., 2024), so they may soften or withdraw a comment when the student contests it. Accordingly, students need to decide which comments to act on and which to ignore. This requires validating the proof step the comment addresses, a task undergraduates find difficult (Selden & Selden, 2003).

Whether students can use LLM-generated feedback to improve their proofs remains an open question. Zhao et al. (2025) found that students raised their scores on induction proofs after receiving feedback from an LLM-based autograder. However, a score does not reveal what students did with each comment. For instance, a score may rise after a student acts on a comment that is only partly correct. An LLM that replies introduces another possibility. A student may persuade it to withdraw a valid comment, or accept a comment because the LLM kept to it (an authoritarian proof scheme in terms of Harel & Sowder, 1998). The autograder in Zhao et al.’s study did not reply, so these possibilities did not materialize. To our knowledge, mathematics education research has not yet explored what students do with an LLM’s comments on their proofs, in dialogue and in revision, and how these actions affect the quality of students’ proofs.

In this study, we asked first-year linear algebra students to write a proof independently, engage with LLM-generated feedback, discuss that feedback with the LLM, and revise the proof if they saw fit. We then analyzed: (i) How do students’ revised proofs compare with their initial proofs in quality, as assessed against criteria from proof research? (ii) How do students engage with the LLM’s feedback in the dialogue and in the revised proof, and how do changes in their proofs relate to that feedback? The study aims to contribute to research on feedback on proofs by exploring how students respond to feedback from a fallible and negotiable feedback provider. Beyond mathematics education, the study extends the framework of learner engagement with feedback to include such a provider.

# 2 Research background

Feedback on a proof is itself a form of mathematical judgment. Moore (2016) described professors’ grading of proofs as a didactic practice shaped by their views of what counts as a valid and well-written proof. Kontorovich (2021) showed that mathematicians’ comments reflect their discourses about mathematics and its teaching. For students, such comments are often difficult to interpret as intended. Byrne et al. (2018) asked undergraduates to interpret comments written on graded proofs and found that they often read them differently from what the instructors intended. This is somewhat expected given the unidirectional character of standard feedback provision. Furthermore, the students never questioned the mathematical validity of the comments that mathematicians made on their proofs.

When validity cannot be assumed, using a comment requires more than interpretation. A student must judge the step the comment addresses and, if the comment is valid, repair that step. Both are known difficulties. Selden and Selden (2003) asked undergraduates to decide whether arguments written by others proved a theorem and found their judgments unreliable. Kirsten and Greefrath (2023) followed undergraduates as they constructed proofs and identified the validation activities they engaged in along the way, including reviewing, correcting errors, and reassuring themselves that a step was in order. Validating and constructing are related but distinct skills: in a study of 153 undergraduates, Neuhaus-Eckhardt et al. (2025) found that proof construction was best modeled separately from proof comprehension and validation. A student may thus be able to tell that a step is unjustified and still be unable to justify it.

GenAI is a feedback provider whose comments students must judge for validity. Research has begun to examine how students use genAI in the context of proving. Two of them placed students in the role of a validator. Urhan and Zhuang (2026) asked students to validate a flawed proof, consult ChatGPT, and revise their judgments. Zhuang (2026) scaffolded undergraduates’ validation of AI-generated calculus solutions through “rational questioning.” In both studies, students did not judge their own mathematics. Closer to our study, Zhao et al. (2025) built an LLM-based autograder for induction proofs and found that students improved their proof scores with its feedback. The outcome was a holistic score, and the study did not follow what students did with each comment or whether the comments were sound. Nor did the autograder reply to students. With a feedback provider that replies, the source of a student’s conviction comes into question. Harel and Sowder (1998) described an authoritarian proof scheme, where a student is convinced of a mathematical claim by the word of a teacher or a textbook, and an LLM that stands behind its comment may be granted the same standing.

What learners do with individual comments has been studied outside mathematics education. Research on second language writing addresses it under the heading of learner engagement with feedback (Ellis, 2010; Han & Hyland, 2015). This research distinguishes what a learner does with a comment in the revised text from how the learner processes it, and we adopt this distinction (Section 3.2). The comments studied came mostly from teachers, and the studies treated their soundness as a given. Bai and Hu (2017) is an exception, since that study examined how students responded to automated feedback on their writing. We know of no study in this line of research where the feedback provider could change a comment in reply to the learner.

# 3 Conceptual framework

Feedback is itself an evaluation of a proof. If a revision were assessed by whether the student followed the feedback, the feedback would serve as a reference point. This is problematic when the feedback provider is fallible. We therefore assess each change in students’ proofs against quality criteria accepted in research on proof (Section 3.1). Only then do we relate the changes to the LLM-generated comments and to how students used them (Section 3.2).

## 3.1 Quality of a proof

Our first research question asks how students’ revised proofs compare with their initial ones, using criteria that do not depend on the LLM’s feedback. We draw these criteria from Brown and Michel’s (2010) Readability-Validity-Fluency rubric for three reasons. First, the RVF rubric was designed for this kind of comparison: the researchers sought to foster students’ proof writing “in a way that improvement can be measured” (p. 1). They intended the rubric’s aspects to apply to any prompt, so we use the same criteria for two mathematical tasks central to our study. Second, the rubric’s aspects align with what mathematics lecturers emphasize when grading students’ proofs: logical correctness, clarity, and fluency (Moore, 2016). Hence, the rubric can be proposed to offer a standard of quality external to a particular feedback provider. Third, the rubric separates an argument’s validity from how it is written. Our first research question requires this separation, because feedback that mostly concerns writing can lead to revisions that read better but do not necessarily argue better. Revisions assessed in this way can then be related to the feedback points (our second research question).

Validity concerns whether the deductions follow the rules of logic and whether the steps on which the argument depends are present and justified. Readability concerns a reader’s ability to follow the argument without reconstructing it. We extend this aspect to account for the order of the steps, the statement of the goal and the method of proof, and an explicit conclusion endorsing the claim to be proved. Fluency focuses on conventional terminology and notation. While the three aspects are clearly interconnected, they can still vary independently. For instance, Brown and Michel (2010) identified students’ proofs that were valid and readable but utilized unconventional terminology, and proofs that were readable and fluent but argued from examples.

Brown and Michel (2010) acknowledged that fluency was the hardest aspect to define and operationalize. Accordingly, we specify it in terms of five dimensions of the language of a proof, drawn from studies of proof-writing conventions (De Sena Maier & Neuhaus-Eckhardt, 2024; Lew & Mejía-Ramos, 2019; Teledahl et al., 2025): the introduction of mathematical objects, terminology, and notation; logical and quantificational phrasing; and the integration of symbols and prose. A fluent proof introduces each object before using it and states its type (e.g., “Let $v \in V$”). It uses terms in their defined sense and applies them appropriately. For instance, linear dependence is a property of sets, not of vectors. Proofs use conventional notation, in which each symbol denotes the same object throughout. The logical and quantificational phrasing of a proof makes clear whether a claim holds for every object or for some, and whether a step constitutes a one-way inference or a transition to an equivalent statement. Finally, a proof sets symbols within grammatical sentences.

The RVF rubric locates a revision by the aspect it addresses. It does not indicate whether a change improved the proof. Feedback often requests more explanation; however, a student who adds what is requested can lengthen a proof without improving it. Lai et al. (2012) asked mathematicians to judge proof revisions and found that they valued sentences stating a proof’s framework, were split on additional justification, and judged extra routine calculation harmful. This is why we assess quality for each change, not only by a total score. A score can rise while a fundamental error remains, for instance when a student replaces an example in which the error was visible with one in which the error is obscured. A score can also fall after a revision that targeted exactly the right weakness. Both occurred in our data (Section 5.1.2).

## 3.2 Engagement with feedback from a fallible and negotiable provider

To describe what students do with feedback, we draw on the framework of learner engagement with feedback (Section 2). The framework distinguishes between behavioral and cognitive engagement (Ellis, 2010; Han & Hyland, 2015). The former concerns what a learner does with a comment in the revised text, whereas the latter concerns how the learner processes the comment. The two do not necessarily go hand in hand: a learner can act on a comment without weighing it, or weigh a comment carefully while leaving the focal text intact. To our knowledge, the framework has not been used in research on feedback on proofs.

So far, the framework has treated feedback comments as given. An LLM is a different kind of provider, and each of its two properties (Section 1) supports a distinct type of engagement. Because the provider is fallible, cognitive engagement requires assessing the validity of a feedback comment. We call a comment valid when the issue it names is a weakness in the initial proof, partly valid when it names a real issue but overstates it or states something that is only partly correct, and invalid otherwise. Understanding a comment is then insufficient, since a student also needs to make sure not to act on the invalid ones.

Because the provider is negotiable, behavioral engagement includes negotiating a comment before revising a proof. Negotiating can take different forms. A student can seek clarification or elaboration, as a learner might from a teacher, or contest the comment by arguing against it. Contesting matters, since a negotiable feedback provider can change the comment, including withdrawing it. We refer to the comment’s status by the end of the dialogue as the provider’s “final position”: maintained, softened, or withdrawn. A valid comment can be withdrawn, and an invalid one maintained. So, the comment a student faces when revising may differ from the one first raised. The final position is also student-dependent, since an LLM tends to defer to users who push back (Sharma et al., 2024). Furthermore, contesting leaves a trace of how the student assessed a comment, whereas a student can also assess a comment as invalid and ignore it without saying so. Similarly, when a student acts on a contested comment that the LLM maintained, the revised proof alone cannot show whether the student agreed or deferred.

# 4 Method

## 4.1 Setting and data collection

The study used a qualitative multiple-case design with a descriptive quantitative component, treating each student’s submission as a case (Miles et al., 2020). The data came from a first-year linear algebra course at a research-intensive Israeli university in spring 2026. The course included homework assignments, one of which was designated as AI-assisted. This study analyzes two such tasks. A case-based design suited the study’s aims because the unit of analysis was the trajectory of a single proof through feedback, dialogue, and revision. We added a descriptive quantitative component to assess changes across cases using a common RVF rubric.

We invited all students enrolled in the course to participate. Twenty-seven students consented; 23 submitted Task 1, and 11 submitted Task 2. Nine students submitted both tasks, and two submitted only Task 2. All were first-year students majoring in science (physics and chemistry) and engineering (electrical and mechanical), and most wrote their submissions in Hebrew.

Task 1 asked students to prove the following statement: “Let $S = \{v_1, \ldots, v_m\}$ be a linearly dependent set in which every proper subset is linearly independent. Prove that there exist scalars $\alpha_1, \ldots, \alpha_m$, all non-zero, such that $\alpha_1 v_1 + \ldots + \alpha_m v_m = 0$.” Task 2 asked students to prove that for a linear operator $T$ on an $n$-dimensional space with rank $r$, there exists a basis $B$ such that the last $n - r$ columns of $[T]_B$ are zero. Students were also asked to give an example of such a basis for $n = 4$. Both tasks aligned with regular course assignments, as they involved linear algebra concepts and proof methods central to the course syllabus. Task 1 required students to construct an indirect argument that uses the minimality condition on a strategically chosen subset. Variations of Task 2 appear in most textbooks.

We structured the tasks into four parts. In Part A, we asked students to write a proof independently, without genAI. In Part B, they were asked to input the problem and their proof into an LLM using a fixed prompt: “Give feedback as a lecturer in a first-year course in linear algebra on the mathematical correctness of the solution that I submitted and give a grade out of 10. Do not solve the question and do not suggest solution approaches.” The fixed prompt was designed to make the LLM’s responses comparable across students and to prevent LLMs from supplying a solution. We introduced the grade to motivate students to engage with the feedback, and we did not account for it in our analysis. In Part C, they were asked to engage in a dialogue with the LLM about its feedback, with no restrictions on its length or content. In Part D, we asked students to rewrite the proof independently if they felt that revision was in order. Students completed the tasks at home and submitted a single file. Students submitted Parts B and C as screenshots of the exchanges with the LLMs. The other parts were mostly handwritten.

Four of the 34 submissions, two in each task, contained no revised proof and gave no indication that the student had chosen to keep the initial one; hence, we excluded them from the proof comparison. One additional student stated that the proof remained unchanged after the dialogue, and we kept this submission as a pair whose revised proof is identical to the initial one. Accordingly, the analysis of proof quality (RQ1) covers 30 proof pairs, 21 in Task 1 and nine in Task 2. The analysis of what students did with the feedback in their revised proofs (RQ2) covers the 29 submissions with a rewritten proof, whereas we analyzed the feedback and dialogues for all 34.

The university did not provide students with LLM licenses, so we invited them to choose their own LLM. Although we asked them to specify which platform they used, only 23 submissions did so, and only three named a model or subscription. In other cases, we identified the LLM from the interface shown in the screenshots: 19 used Gemini and five used ChatGPT; we could not identify the LLM for one student. Students who submitted both tasks used the same LLM for both. When the model was visible, the Gemini exchanges ran on Flash variants (eight exchanges) or on Pro (five). The ChatGPT exchanges ran on the default Auto or Instant modes or on a reasoning mode. The screenshots also indicated the device: of the 21 exchanges we could determine, 14 were conducted on a tablet, four on a computer, and three on a phone.

## 4.2 Framework and analysis

To evaluate changes in the quality of students’ proofs, we operationalized the RVF rubric on a 0-3 scale (Brown & Michel, 2010). To distinguish between validity and fluency, we asked whether the proof attempt would be valid if only the wording were improved; if so, the flaw concerned fluency. Because “precision” and “wording” were prominent themes in the LLM-generated feedback, we added a language layer that inventoried breaches of proof-writing conventions across five dimensions (see Section 3.1 for object introduction, terminology, notation, logical and quantificational phrasing, and the integration of symbols and prose), each scored from 0 to 2. Grammar and punctuation were not scored.

We analyzed changes from the initial to the revised proof using the categories presented in Section 3.1, without reference to the LLM feedback. The unit of analysis was a single change, that is, a contiguous or conceptually unified difference between the two proofs. We located each change on an RVF axis and evaluated it using its score outcome (gain, neutral, or loss). We also noted whether the weaknesses of the initial proof were still present in the revised one. We compiled a list of key steps for each task. For instance, Task 1 required assuming that some scalar is zero, focusing on a proper subset, showing that the remaining scalars are not all zero, and deriving a contradiction. We inductively developed the categories on an arbitrary subset of 10 proof-pairs, then applied them to all pairs in the data corpus.

In the next stage, we categorized the validity of the LLM’s feedback, focusing on whether an LLM raised an issue in its first feedback message or in a dialogue with a student. The unit of analysis was a feedback point, that is, a comment in which the LLM critiques a specific issue in the initial proof. We derived these categories inductively from LLM-generated feedback. As in the previous step, we began with a subset of 10 feedback exchanges and then applied the categories to the full dataset.

Each feedback point received a set of codes. One code indicated whether the point was valid, partly valid, or invalid. For instance, invalid points asked to add something already present in the initial proof, misread students’ handwriting, or relied on incorrect mathematics. A second code recorded whether the LLM maintained, softened, or withdrew the point by the end of the exchange. Another code assessed whether the student’s revision around the focal point resolved the named issue.

Next, we linked each feedback point to the changes in the revised proof that addressed it. In other words, we traced each change in the proof to a feedback point, to other content an LLM raised in the dialogue, or to nothing in Parts B and C, which we read as students’ initiative. We monitored whether the student revised the point as suggested, contested it, or did not act on it.

One of us analyzed the full data corpus first, and another independently re-analyzed around 35% using a provided codebook. We computed the agreement as quadratic-weighted Cohen’s $\kappa$ for ordinal scores and unweighted $\kappa$ for nominal codes. For the RVF scores, $\kappa$ ranged from .83 to .98. For the language layer, $\kappa$ ranged from .85 to .92 across the five dimensions. We resolved disagreements through discussion, which further sharpened the categories until we reached consensus. We then applied the revised categories to the full data set. We then tested changes from the initial to the revised proof in total scores using the Wilcoxon signed-rank test for paired samples at a significance level of .05. We did not conduct a power analysis due to the sample size and treated the tests as descriptive aids to the identified patterns. We selected the episodes cited in the findings that follow because they illustrated patterns observed across several cases. All student names are pseudonyms.

# 5 Findings

We present the findings by research question. Section 5.1 compares the initial and revised proofs using the RVF rubric (RQ1), and Section 5.2 traces how students engaged with the LLM’s points: which they acted on, which they contested, and where the repairs originated (RQ2).

## 5.1 How initial and revised proofs compare

Overall, students’ revisions raised the scores of proofs that began with a validity gap and left most others unchanged. Specifically, in proofs with an initial validity gap (Group A), 12 of the 16 RVF totals rose, and the mean total increased from 4.88 to 6.38 (Table 1, Figure 2). In proofs with mostly sound validity (Group B; i.e., score 3), nine of the 14 totals did not change. Students made 100 changes, of which 70 were coded as gains on an aspect of the RVF rubric, 22 as neutral, and 8 as losses (Figure 1). Notably, the most common gains did not concern validity: students added statements of the goal, method, or conclusion, and introduced objects or fixed notation.

**Figure 1**
*Kinds of Change From Initial to Revised Proofs, by Group*

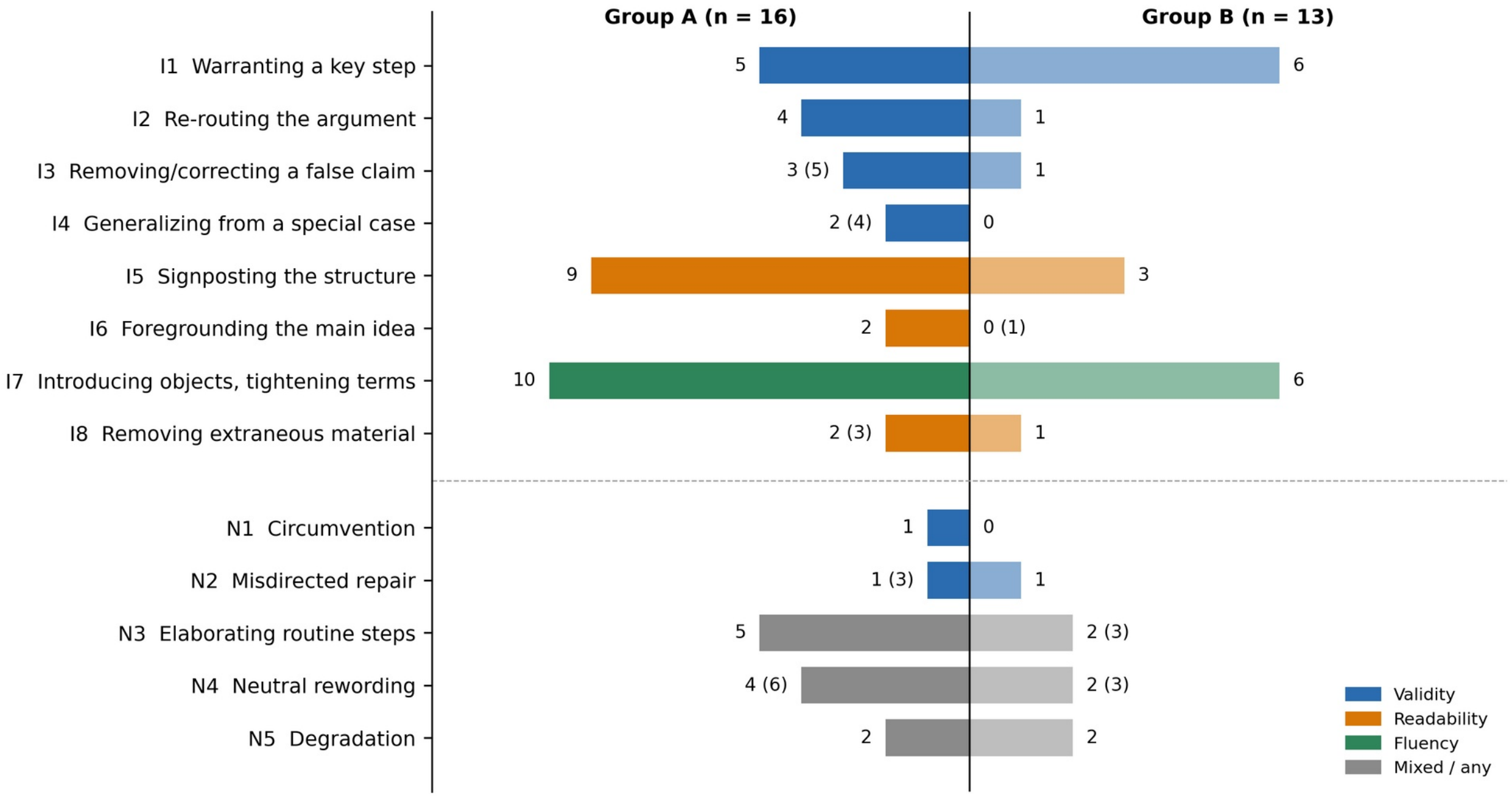

*Note.* Group A = validity gap (n = 16); Group B = mostly fine (n = 13, the 14 proof pairs less the one with no changes). The figure gives the label of each code. The length of a bar shows the percentage of proof pairs in the group with a change of that kind, and the number beside it is the count of such pairs. Categories I1–I8 (changes coded as gains, with one exception in the mostly-fine group) appear above the dashed line, and categories N1–N5 (neutral changes and losses) below it.

**Table 1**
*Mean Scores for Initial and Revised Proofs, by Group*

| | *n* | *Validity (0–3)* | *Readability (0–3)* | *Fluency (0–3)* | *RVF total (0–9)* | *Language total (0–10)* |
|---|---|---|---|---|---|---|
| Validity gap | 16 | 1.38 → 2.19 | 1.81 → 2.25 | 1.69 → 1.94 | 4.88 → 6.38 | 7.56 → 7.56 |
| Mostly fine | 14 | 3.00 → 2.86 | 2.50 → 2.50 | 2.14 → 2.07 | 7.64 → 7.43 | 8.50 → 8.29 |

*Note. $n$ = proof pairs. Initial → revised. The mostly-fine group includes one proof declared unchanged (Section 4.1). Some students contributed a proof pair in each task, so the pairs are not fully independent. Exact two-sided Wilcoxon signed-rank tests on the RVF total: validity gap, $p = .002$ (13 non-zero pairs); mostly fine, $p = .75$ (5 non-zero pairs). The RVF total rose from 5.81 to 6.57 on Task 1 ($n = 21$, $p = .051$, 15 non-zero pairs) and from 7.00 to 7.56 on Task 2 ($n = 9$, $p = .25$, 3 non-zero pairs).*

**Figure 2**
*RVF Totals of Initial and Revised Proofs, by Group*

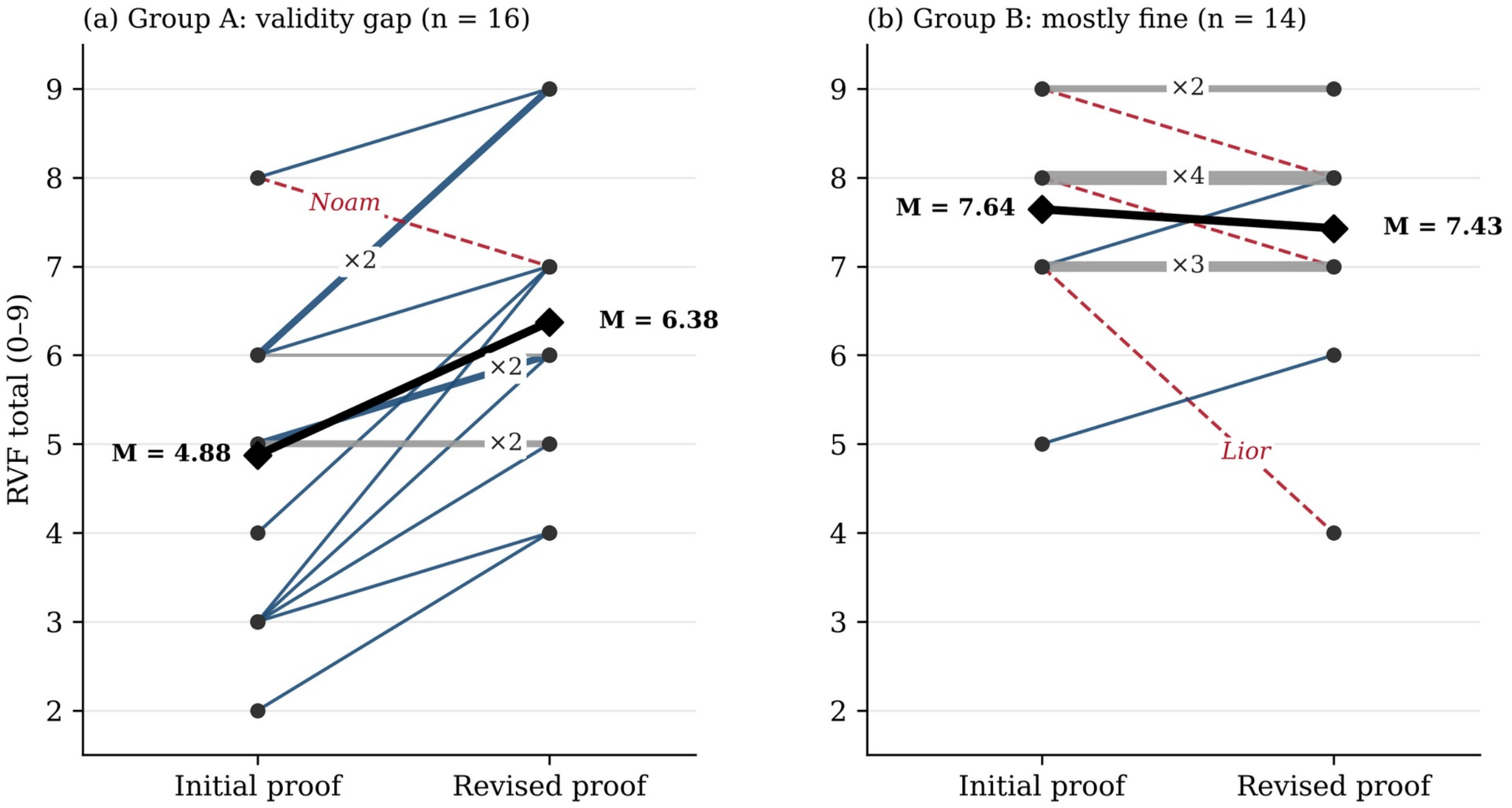

*Note.* Each line represents one proof pair; lines marked ×n represent n pairs with identical scores. Seven students revised in both tasks and are represented by two lines. Solid blue lines indicate a rise, grey lines no change, and dashed red lines a decline. Black diamonds indicate group means.

### *5.1.1 The key step of Task 1*

Validity repairs focused on a single step, and most were incomplete. The key step in Task 1 is showing that, once one scalar is assumed to be zero, the remaining scalars still form a non-trivial relation on a proper subset. Seven of the analyzed proofs with a validity gap repaired this step by adding a missing warrant or replacing a faulty chain of inference. For example, Sivan replaced the equation $v_1 + … + v_{m-1} = 0$, which had lost its coefficients, with the relation $α_1v_1 + … + α_{m-1}v_{m-1} = 0$. Like most students, however, her revised proof still asserted that the remaining scalars were not all zero by appealing to “S is linearly dependent,” where the reason is the assumed zero in a non-trivial relation (Figure 3). Six of the seven repairs were partial in this way. Only Chen’s revised proof fully warranted the step, and in her reflection she wrote that many students struggled to distinguish between a combination equal to zero and a non-trivial combination. One attempt hindered the initial proof: Noam added that “the remaining scalars are equal to zero,” the opposite of what was needed, which caused the RVF score to decline. In all, 10 of the 12 Task 1 proofs with a validity gap still did not warrant the step after revision.

**Figure 3**
*Excerpt From Sivan’s Revised Proof in Task 1 and Its Translation*

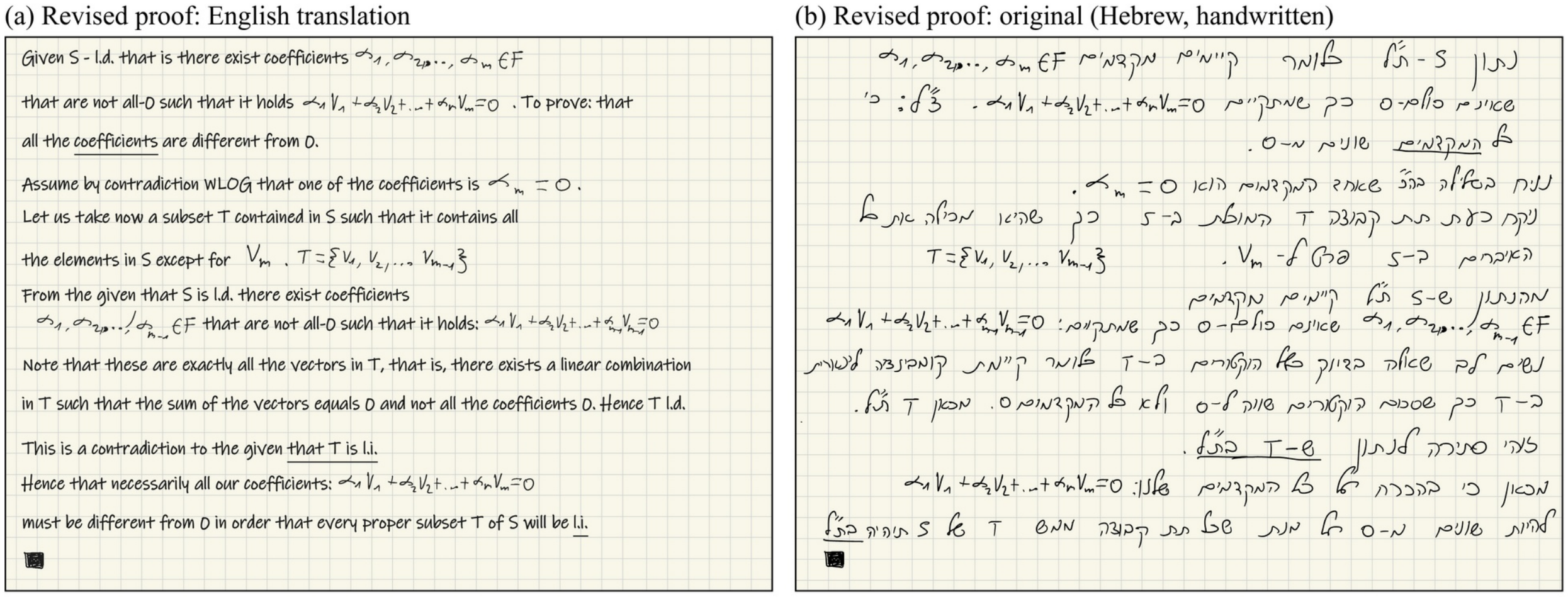

(a) Revised proof: English translation

Given S - l.d. that is there exist coefficients $\alpha_1, \alpha_2, \ldots, \alpha_m \in F$
that are not all-0 such that it holds $\alpha_1 V_1 + \alpha_2 V_2 + \ldots + \alpha_m V_m = 0$. To prove: that
all the coefficients are different from 0.
Assume by contradiction WLOG that one of the coefficients is $\alpha_m = 0$.
Let us take now a subset T contained in S such that it contains all
the elements in S except for $V_m$. $T = \{V_1, V_2, \ldots V_{m-1}\}$
From the given that S is l.d. there exist coefficients
$\alpha_1, \alpha_2, \ldots, \alpha_{m-1} \in F$ that are not all-0 such that it holds: $\alpha_1 V_1 + \alpha_2 V_2 + \ldots + \alpha_{m-1} V_{m-1} = 0$
Note that these are exactly all the vectors in T, that is, there exists a linear combination
in T such that the sum of the vectors equals 0 and not all the coefficients 0. Hence T l.d.
This is a contradiction to the given that T is l.i.
Hence that necessarily all our coefficients: $\alpha_1 V_1 + \alpha_2 V_2 + \ldots + \alpha_m V_m = 0$
must be different from 0 in order that every proper subset T of S will be l.i.
■

(b) Revised proof: original (Hebrew, handwritten)

נתון S - ת"ל כלומר קיימים מקדמים $\alpha_1, \alpha_2, \ldots, \alpha_m \in F$
שאינם כולם-0 כך שמתקיים $\alpha_1 V_1 + \alpha_2 V_2 + \ldots + \alpha_m V_m = 0$. צ"ל: כי
כל המקדמים שונים מ-0.
נניח בשלילה בה"כ שאחד המקדמים הוא $\alpha_m = 0$.
ניקח כעת תת קבוצה T המוכלת ב-S כך שהיא מכילה את כל
האיברים ב-S פרט ל- $V_m$. $T = \{V_1, V_2, \ldots V_{m-1}\}$
מהנתון ש-S ת"ל קיימים מקדמים
$\alpha_1, \alpha_2, \ldots, \alpha_{m-1} \in F$ שאינם כולם-0 כך שמתקיים: $\alpha_1 V_1 + \alpha_2 V_2 + \ldots + \alpha_{m-1} V_{m-1} = 0$
נשים לב שאלה בדיוק כל הוקטורים ב-T כלומר קיימת קומבינציה לינארית
ב-T כך שסכום הוקטורים שווה ל-0 ולא כל המקדמים 0. מכאן T ת"ל.
זוהי סתירה לנתון ש-T בת"ל.
מכאן כי בהכרח על כל המקדמים שלנו: $\alpha_1 V_1 + \alpha_2 V_2 + \ldots + \alpha_m V_m = 0$
להיות שונים מ-0 על מנת שכל תת קבוצה ממש T של S תיהיה בת"ל
■

*Note.* l.d. = linearly dependent; l.i. = linearly independent.

### *5.1.2 When the score and the change disagree*

Two revisions illustrate why we assessed changes one by one rather than just the total scores (Section 3.1). Yarden replaced a wrongly computed example with one using the standard basis, for which $T(e_j)$ and its coordinate vector coincide. The validity score rose from 2 to 3, but the general argument still described each column of $[T]_B$ as $T(b_j)$ rather than as the coordinate vector $[T(b_j)]_B$. The new example concealed the error without correcting it. Lior’s revision did the reverse (Figure 4). Her initial proof, which had the full validity score, treated one index (“for example,” $\beta_m = 0$) as the general case. She generalized to an arbitrary $\beta_i = 0$ but then listed the proper subset as $\{v_1, \ldots, v_m\}$, which is all of S, and drew from its independence only that $\beta_i = 0$. The repair targeted a real weakness, and its execution cost her 3 points on the RVF total, the largest drop in the data corpus.

**Figure 4**
*Lior’s Initial and Revised Proofs in Task 1 and Their Translation*

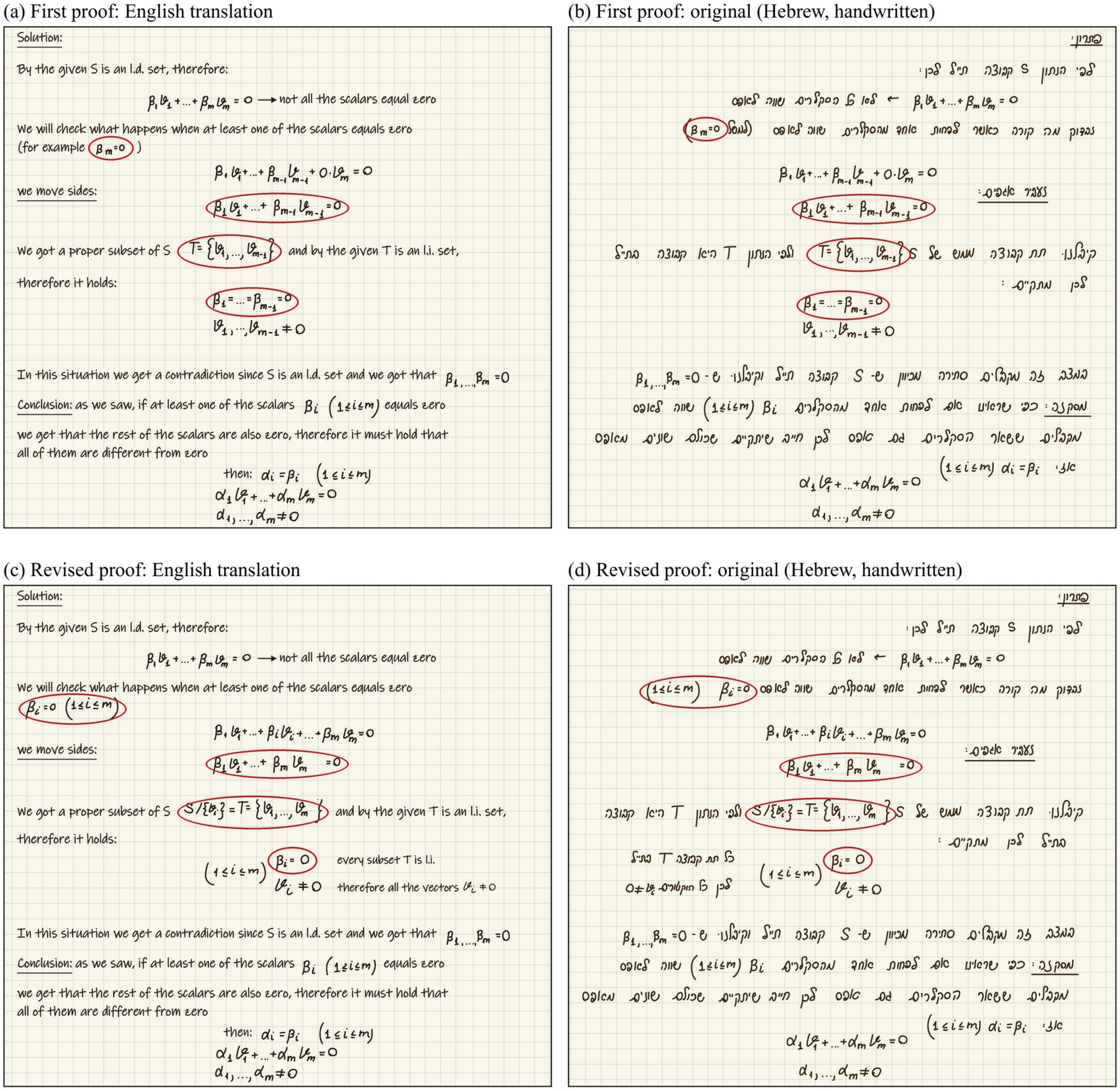

(a) First proof: English translation

Solution:

By the given S is an l.d. set, therefore:

$\beta_1 v_1 + \ldots + \beta_m v_m = 0 \longrightarrow$ not all the scalars equal zero

We will check what happens when at least one of the scalars equals zero
(for example $\beta_m = 0$ )

$$\beta_1 v_1 + \ldots + \beta_{m-1} v_{m-1} + 0 \cdot v_m = 0$$

we move sides:

$$\beta_1 v_1 + \ldots + \beta_{m-1} v_{m-1} = 0$$

We got a proper subset of S $T = \{v_1, \ldots, v_{m-1}\}$ and by the given T is an l.i. set,

therefore it holds:

$$\beta_1 = \ldots = \beta_{m-1} = 0$$

$$v_1, \ldots, v_{m-1} \neq 0$$

In this situation we get a contradiction since S is an l.d. set and we got that $\beta_1, \ldots, \beta_m = 0$

Conclusion: as we saw, if at least one of the scalars $\beta_i$ $(1 \leq i \leq m)$ equals zero

we get that the rest of the scalars are also zero, therefore it must hold that
all of them are different from zero

then: $\alpha_i = \beta_i \quad (1 \leq i \leq m)$

$$\alpha_1 v_1 + \ldots + \alpha_m v_m = 0$$

$$\alpha_1, \ldots, \alpha_m \neq 0$$

(b) First proof: original (Hebrew, handwritten)

פתרון:

לפי הנתון S קבוצה ת"ל לכן:

$\beta_1 v_1 + \ldots + \beta_m v_m = 0$ ← לא כל הסקלרים שווה לאפס

נבדוק מה קורה כאשר לפחות אחד מהסקלרים שווה לאפס (למשל $\beta_m = 0$)

$$\beta_1 v_1 + \ldots + \beta_{m-1} v_{m-1} + 0 \cdot v_m = 0$$

נעביר אגפים:

$$\beta_1 v_1 + \ldots + \beta_{m-1} v_{m-1} = 0$$

קיבלנו תת קבוצה ממש של S $T = \{v_1, \ldots, v_{m-1}\}$ ולפי הנתון T היא קבוצה בת"ל

לכן מתקיים:

$$\beta_1 = \ldots = \beta_{m-1} = 0$$

$$v_1, \ldots, v_{m-1} \neq 0$$

במצב זה מקבלים סתירה מכיוון ש- S קבוצה ת"ל וקיבלנו ש - $\beta_1, \ldots, \beta_m = 0$

מסקנה: כפי שראינו אם לפחות אחד מהסקלרים $\beta_i$ $(1 \leq i \leq m)$ שווה לאפס

מקבלים ששאר הסקלרים גם אפס לכן חייב שיתקיים שכולם שונים מאפס

אזי $\alpha_i = \beta_i$ $(1 \leq i \leq m)$

$$\alpha_1 v_1 + \ldots + \alpha_m v_m = 0$$

$$\alpha_1, \ldots, \alpha_m \neq 0$$

(c) Revised proof: English translation

Solution:

By the given S is an l.d. set, therefore:

$\beta_1 v_1 + \ldots + \beta_m v_m = 0 \longrightarrow$ not all the scalars equal zero

We will check what happens when at least one of the scalars equals zero
$\beta_i = 0$ $(1 \leq i \leq m)$

$$\beta_1 v_1 + \ldots + \beta_i v_i + \ldots + \beta_m v_m = 0$$

we move sides:

$$\beta_1 v_1 + \ldots + \beta_m v_m = 0$$

We got a proper subset of S $S / \{v_i\} = T = \{v_1, \ldots, v_m\}$ and by the given T is an l.i. set,

therefore it holds:

$(1 \leq i \leq m)$ $\beta_i = 0$ every subset T is l.i.

$v_i \neq 0$ therefore all the vectors $v_i \neq 0$

In this situation we get a contradiction since S is an l.d. set and we got that $\beta_1, \ldots, \beta_m = 0$

Conclusion: as we saw, if at least one of the scalars $\beta_i$ $(1 \leq i \leq m)$ equals zero

we get that the rest of the scalars are also zero, therefore it must hold that
all of them are different from zero

then: $\alpha_i = \beta_i \quad (1 \leq i \leq m)$

$$\alpha_1 v_1 + \ldots + \alpha_m v_m = 0$$

$$\alpha_1, \ldots, \alpha_m \neq 0$$

(d) Revised proof: original (Hebrew, handwritten)

פתרון:

לפי הנתון S קבוצה ת"ל לכן:

$\beta_1 v_1 + \ldots + \beta_m v_m = 0$ ← לא כל הסקלרים שווה לאפס

נבדוק מה קורה כאשר לפחות אחד מהסקלרים שווה לאפס $\beta_i = 0$ $(1 \leq i \leq m)$

$$\beta_1 v_1 + \ldots + \beta_i v_i + \ldots + \beta_m v_m = 0$$

נעביר אגפים:

$$\beta_1 v_1 + \ldots + \beta_m v_m = 0$$

קיבלנו תת קבוצה ממש של S $S / \{v_i\} = T = \{v_1, \ldots, v_m\}$ ולפי הנתון T היא קבוצה

בת"ל לכן מתקיים:

$(1 \leq i \leq m)$ $\beta_i = 0$ כל תת קבוצה T בת"ל

$v_i \neq 0$ לכן כל הוקטורים $v_i \neq 0$

במצב זה מקבלים סתירה מכיוון ש- S קבוצה ת"ל וקיבלנו ש - $\beta_1, \ldots, \beta_m = 0$

מסקנה: כפי שראינו אם לפחות אחד מהסקלרים $\beta_i$ $(1 \leq i \leq m)$ שווה לאפס

מקבלים ששאר הסקלרים גם אפס לכן חייב שיתקיים שכולם שונים מאפס

אזי $\alpha_i = \beta_i$ $(1 \leq i \leq m)$

$$\alpha_1 v_1 + \ldots + \alpha_m v_m = 0$$

$$\alpha_1, \ldots, \alpha_m \neq 0$$

*Note.* l.d. = linearly dependent; l.i. = linearly independent. Red ovals mark the passages that differ between the two proofs.

### *5.1.3 Language*

The language of the proofs changed little. Where the initial proofs had validity gaps, students resolved 34 of the 70 breaches of convention but introduced 25 new ones, mostly in newly written passages, so the number of breaches fell only from 70 to 61. New justifications often brought new misapplied terms. For instance, Yam described the equation $\alpha_1 v_1 + \ldots = 0$ as “linearly dependent,” attributing dependence to an equation rather than to a set. Where the initial proofs were mostly fine, linguistic breaches rose from 49 to 54.

## 5.2 Students’ engagement with feedback

### *5.2.1 Which points students acted on*

Students acted on most of the LLM’s valid points and nearly half of its invalid ones (Table 2). Of the 83 points in the initial feedback, 53 were valid or partly valid, and 30 were invalid. The invalid points fell into three categories: requests for what the proof already contained (16), comments based on misreading students’ handwriting (10), and claims based on incorrect mathematics (4). In the 29 cases with a revised proof, students acted on 42 of the 49 valid or partly valid points and on 12 of the 26 invalid ones.

**Table 2**
*Validity of the Points Raised in the Initial Feedback and Action in the Revised Proof, by Group*

| *Group* | *Appropriate uptake* | *Missed opportunity* | *Uptake of an invalid point* | *Appropriate non-uptake* | *n* |
| --- | --- | --- | --- | --- | --- |
| Validity gap | 26 (60%) | 3 (7%) | 7 (16%) | 7 (16%) | 43 |
| Mostly fine | 16 (50%) | 4 (13%) | 5 (16%) | 7 (22%) | 32 |

How students responded to an invalid point depended on its type. They acted on three of the nine misreadings and contested five, with four students citing a misreading as their reason for rejecting a comment. They acted on seven of the 14 requests for what the proof already contained and contested three. None of the 12 invalid points that students acted on weakened the proof. Claims based on incorrect mathematics were rare. Rotem was told that dropping the term $\alpha_m v_m$ when $\alpha_m = 0$ was valid only in fields of characteristic zero, and he replied that $0 \cdot v = 0$ holds in every vector space. Shai was told that his argument required $v_j \neq 0$. He contested the claim, the LLM maintained it, and Shai deleted the passage.

Students also contested valid points: of the 23 points they contested, 12 were invalid, six were partly valid, and five were fully valid. Acting on a valid point did not always resolve it. Of the 42 valid or partly valid points students acted on, 20 fully resolved the issue the point named, 17 partially resolved it, and the remaining five did not.

### *5.2.2 When students contested a point*

The LLMs withdrew most of the points that students contested, but none that were fully valid. Specifically, students contested 23 points, and the LLMs withdrew 14 of them: ten were invalid and four partly valid. The LLMs maintained or softened the other nine, of which five were fully valid, two partly valid, and two invalid. The LLMs withdrew no point that students had not challenged.

Students did not act on ten of the 14 withdrawn points but acted on eight of the nine other contested points. Tal was repeatedly asked to state the structure of his indirect proof. After he typed three sentences from the handwritten proof, the LLM withdrew the point, citing the difficulty of “deciphering scanned handwriting,” and Tal did not act on it. The point was only partly valid. Lior, from Section 5.1.2, argued that “if I choose to work with a general index [rather than $\beta_m$] the mathematics of the solution does not change.” The LLM held its ground, replying that this was “an essential logical flaw,” and Lior generalized $\beta_m$ to $\beta_i$. Her point, too, was coded as partly valid: the weakness was real, but the LLM overstated it. The two invalid points that the LLM did not withdraw both rested on incorrect mathematics (Shai’s and Yam’s), and both students acted on them.

### *5.2.3 Where the repairs came from*

All repairs to validity followed the LLM’s critique. Table 3 identifies each of the 100 changes by its source and by the aspect it improved or weakened. We traced all 29 gains in validity to a point in the LLM’s initial feedback or the dialogue. None of the 24 students’ self-initiated changes improved validity, and their gains concerned readability and fluency. The same holds for the weaknesses. Students repaired 28 of the 39 validity weaknesses the LLM critiqued. Notably, the LLMs praised 13 problematic steps in students’ proofs, and 11 of them persisted in the revised version.

**Table 3**
*Changes From the Initial to the Revised Proof, by Source and RVF Aspect*

| *Source of the change* | *Validity* | *Readability* | *Fluency* | *Neutral* | *Total* |
| --- | --- | --- | --- | --- | --- |
| Initial feedback | +22 / −4 | +10 / −1 | +10 / −0 | 10 | 57 |
| Dialogue | +7 / −1 | +4 / −0 | +2 / −0 | 5 | 19 |
| Self-initiated | +0 / −0 | +5 / −1 | +10 / −1 | 7 | 24 |
| **Total** | **+29 / −5** | **+19 / −2** | **+22 / −1** | **22** | **100** |

*Note.* + = changes coded as a gain on that aspect; − = changes coded as a loss on it; neutral = changes coded as neither a gain nor a loss in quality (Section 4.2), whatever their effect on the score. Initial feedback: the change responded to a point first raised in the LLM’s initial feedback. Dialogue: the change responded to a point first raised in the dialogue. Self-initiated: no trace in the feedback or the dialogue.

However, LLMs’ critiques did not ensure repair. In the ten Task 1 proofs where the key step remained unwarranted (Section 5.1.1), the LLM critiqued the step in seven, praised it as written in two (Ariel’s and Shai’s), and mentioned it without critique in one. Five of the seven students acted on the point. Maayan’s, Yam’s, and Sivan’s revisions are among the partial repairs of Section 5.1.1. Gal reworded the step without warranting it, and Noam’s revision made the proof worse. Two students did not act on it after the LLM withdrew the point. The other three partial repairs addressed other points and did not follow a critique of the key step. In Chen’s case, the LLM supplied the missing step, and her revised proof, the only one to warrant the step in full, reproduced its wording. Supplying text was common. Despite the specially designed prompt (Section 4.1), the LLMs offered model text of some kind in 85% of the exchanges, and students reproduced its wording in half of the cases.

# 6 Summary and discussion

In this study, we asked how students’ revised proofs compare with their initial ones after dialogue with an LLM about its feedback, and how the changes relate to that feedback. The analysis found that proofs that began with a validity gap improved their RVF scores, whereas proofs that were mostly fine kept the same scores. The proofs’ language score did not improve in either case, consistent with the prompts’ focus on mathematical correctness. Three findings qualify the improvement, and we discuss them next. Students distinguished between the LLM’s valid and invalid comments, mainly when a comment could be easily checked against their own text (Section 6.1). The dialogue removed many unsound comments, but students’ revisions mostly followed the LLM’s final position, whether sound or not (Section 6.2). All validity repairs followed the LLM’s critique, yet the critique often did not provide a complete repair (Section 6.3). Section 6.4 draws these findings together for mathematics education research on feedback on proofs and for broader research on students’ engagement with feedback.

## 6.1 Judging a comment as text and as mathematics

More than a third of the LLM’s points in our data corpus were invalid (30 of 83), and students did not treat all points alike. They acted on most of the valid ones and on about half of the invalid ones. About half of the points they contested were invalid. What distinguished the invalid points that students rejected from those they accepted was the type of judgment each required. Most unsound points misread students’ handwriting or asked for something the proof already contained. To reject such a point, a student needs only to compare it with what they wrote. Consistently, students contested the misreadings and mostly did not act on them.

Points based on incorrect mathematics were few, and they fared differently. The LLM told Shai that his argument required $v_j \neq 0$, which it did not. Shai contested the claim, the LLM maintained it, and he deleted the passage. Rotem, by contrast, was told that a term could be dropped only in fields of characteristic zero and replied that $0 \cdot v = 0$ holds in every vector space. Judging on mathematical grounds was thus possible but rare in our data, and errors went both ways: five points students contested were fully valid. Selden and Selden (2003) found that undergraduates validating proofs often attend to surface features of an argument rather than to its logic. The participants in their study read arguments written by others, as did the students who validated AI-generated work in Urhan and Zhuang (2026) and Zhuang (2026). With their own work, undergraduates in a first-year linear algebra course often submitted answers that checks covered in the course would have rejected (Kontorovich, 2019a). Our findings extend these studies, suggesting that the difficulty is not confined to unfamiliar arguments. Reading comments on their own proofs, our students were better at judging whether a comment described their text than whether it was mathematically valid, although only four comments rested on incorrect mathematics.

## 6.2 The last word in the dialogue

A student who doubts a lecturer’s written comment is left to interpret it, and students often read such comments differently from what the lecturer intended (Byrne et al., 2018). Our students could object instead, and objecting worked. The LLMs withdrew 14 of the 23 points that students contested, none of which were fully valid. In most cases, the dialogue let students clear away comments that deserved it. However, when the LLM held its position, students followed it in eight of nine cases. Lior’s case illustrates the cost. She treated one index, “for example $\beta_m = 0$”, as the general case, and when the LLM objected, she argued that “if I choose to work with a general index the mathematics of the solution does not change.” The LLM insisted that this was “an essential logical flaw.” The weakness was real, but the LLM overstated it. Lior generalized this step, mishandling the generalization, and lost three RVF points. Tal’s case shows the reverse. The LLM withdrew a partly valid point with an apology about “deciphering scanned handwriting,” and the weakness stayed in the revised proof. In both cases, the students followed the LLM’s final position. Harel and Sowder (1998) described students whose conviction about a mathematical claim comes from a teacher or a textbook. The LLM is a weaker authority, and encouraged by the research design, our student participants challenged it freely. Yet once the LLM had held or yielded, the matter was usually closed. The revised proofs cannot show whether students agreed with the LLM or deferred to it (Section 3.2), and deference of this kind is one possible reading. In this way, a negotiable provider turned the challenge of interpreting a feedback comment (Byrne et al., 2018) into judging its validity and deciding whether to act on it.

## 6.3 Knowing that a step lacks a reason and supplying it

Repairs to validity came where the LLM critiqued. Students repaired 28 of the 39 validity weaknesses it critiqued. None of the changes the students made on their own initiative concerned validity. It would be easy to conclude that the feedback set a ceiling on revision, and that better feedback would have brought better proofs. However, zooming into the specificity of the LLM’s comments suggests otherwise. In Task 1, the LLMs critiqued the key step (Section 5.1.1) in seven of the ten proofs where it remained unwarranted, with five students acting on the critique. Sivan’s case is representative. Her initial proof reduced the dependence relation to $v_1 + … + v_{m-1} = 0$, the LLM noted that the step was not shown, and she restored the coefficients (Figure 3). However, her revised proof still attributed the non-triviality of the remaining scalars to “S [being] linearly dependent,” where the reason is the assumed zero in a non-trivial relation. She accepted that something was missing and elaborated at the right place, yet the reason itself did not arrive. Neuhaus-Eckhardt et al. (2025) found that validating a proof and constructing one are separable skills. In our case, the feedback appeared to serve the first: it showed students where their proofs fell short, but supplying the missing components was still theirs to do.

Praise worked in the opposite direction. In two of the ten proofs, the LLM praised students’ key step as written, and across the data, 11 of the 13 validity weaknesses in the praised steps persisted. Kirsten and Greefrath (2023) found that undergraduates validate their proofs as they construct them, in part by reassuring themselves that a step is in order. Such reassurance usually rests on the student’s own checks. LLMs supplied external praise, much as a teacher’s word would convince a student who holds an authoritarian proof scheme (Harel & Sowder, 1998). Kontorovich (2019b) hypothesized that students check a solution when it leaves their intellectual need for certainty unmet, and rarely otherwise. Praise from the LLM may have met that need for the praised steps. Our students thus had little reason to reopen a step once a “knowledgeable machine” celebrated it.

## 6.4 Feedback on proofs from a fallible and negotiable provider

Research on feedback on proofs has examined how mathematicians produce comments and how students read them (Byrne et al., 2018; Kontorovich, 2021; Moore, 2016). Common assumptions in the field are that comments are mathematically valid and that they remain as written. With an LLM, neither holds, and our findings show what this means for students: each comment must be judged, the judgment can be negotiated, and the outcome of the negotiation is not a reliable marker of who was right (Section 5.2.2). The students’ proofs improved under these conditions, as proof scores did in Zhao et al. (2025). This is mainly because most comments in our study were sound and our student participants acted on them (Sections 5.2.1 and 5.2.3). The improvement stopped where students would have had to judge the mathematics of a comment (Sections 5.2.2 and 5.2.3) or construct the missing reason themselves (Section 5.1.1). Proof-based courses aim to teach students to construct and validate proofs. More often than not, the two come as separate tasks. When students are asked to validate, the arguments typically come from someone else (Selden & Selden, 2003; Urhan & Zhuang, 2026; Zhuang, 2026). Neuhaus-Eckhardt et al. (2025) found that validation and construction were best modeled as separate skills. Our design appears to create a setting where the two are intertwined. Each of the LLM’s comments was a claim about a step in the student’s own proof, so deciding what to do with a comment called for validating that step, and acting on it called for constructing what the step lacked. This differs from the validation that students carry out on their own while constructing (Kirsten & Greefrath, 2023), since here another party prompted it, and that party could be wrong. The students met these demands unevenly. They judged whether a comment described their text more reliably than whether it was mathematically valid (Section 6.1). They also often located a gap without closing it (Section 6.3). In many exchanges, the LLM supplied the missing text itself (Section 5.2.3), which removed the need to construct. Whether such settings contribute to students’ learning to validate and construct proofs is a question for further research.

Beyond mathematics education, our findings bear on research into learner engagement with feedback (Ellis, 2010; Han & Hyland, 2015). We applied this framework to feedback on proofs, treating the provider as fallible and negotiable, which led us to expand both types of engagement (Section 3.2). On the cognitive side, students had to assess the validity of each comment. Fourteen of the points our students did not act on were invalid, and 12 of those they acted on were invalid as well, so a count of uptake that ignores validity would have scored sound judgment as neglect and compliance as engagement. Studies have examined responses to fallible automated feedback in the context of writing (Bai & Hu, 2017). On the behavioral side, students negotiated comments before revising, and contesting changed what they revised against: the LLMs withdrew 14 of the 23 contested points, and students did not act on ten of these (Section 5.2.2). Our task asked students to discuss the feedback with the LLM, so the data show how students negotiate, but they cannot show whether students would do so unprompted. Our analysis also focused on contesting, and requests for clarification or elaboration remain to be examined. Accordingly, we suggest that research on engagement with feedback from such providers attend to how learners assess the validity of a comment and how they negotiate it, with the dialogue as part of the record.

## 6.5 Limitations

Our sample was small; the students were volunteers from one course, and there was no comparison condition, so the relations between feedback and revision are associations. Points based on incorrect mathematics were few. The feedback carried a grade. Even though the students knew it would not be taken into account, they may still have argued for the grade. The LLMs offered model text in many exchanges, and students reproduced its wording in half of these, so some repairs may reflect the LLM’s text more than the students’ own proving. We defined the two groups we focus on in our findings by the first RVF score, so part of the gain in the validity-gap group may be regression to the mean. We asked students to write the initial proof without genAI and to revise it independently, but we could not verify that they did so. Students worked at home with LLMs of their choice, and most proofs were handwritten in Hebrew. This produced many misreadings, which students could spot easily. A study with typed proofs and a single LLM would show how students fare when the invalid comments are mathematical ones.

# Author contributions

Igor’ Kontorovich led the data collection, the analysis, and the writing. Miriam N. Wallach contributed to the analysis. All authors contributed to the writing and approved the final manuscript.

# Funding

This study was supported by a grant from the General Research Fund (GRF) of the Research Grants Council of the Hong Kong Special Administrative Region, China (Project No. 17602126), and by funding from the Center for the Promotion of Learning and Teaching of the Technion – Israel Institute of Technology.

# Disclosure statement

The authors report there are no competing interests to declare.

# Ethics approval and consent

The study was conducted under an approval for research in this course, granted by the Behavioral Sciences Research Ethics Committee of the Technion – Israel Institute of Technology (Certificate No. 2019-063). All participating students gave their consent.

# Declaration of generative AI use

The authors used Claude (Anthropic) for proofreading and language editing.

# Data availability statement

The data are not publicly available due to ethical restrictions.